\documentclass[final,5p,twocolumn]{elsarticle}

\usepackage{amsmath,amsthm,mathrsfs}
\usepackage{amsfonts,amssymb}
\usepackage{CJK}
\usepackage{multicol}
\usepackage{multirow}
\usepackage{diagbox}
\usepackage{graphicx}
\usepackage{float}
\usepackage{subfigure}
\usepackage[justification=centering]{caption}
\usepackage{appendix}

\usepackage{booktabs}
\usepackage{array}

\newcolumntype{C}[1]{>{\centering\arraybackslash}m{#1}}

\biboptions{numbers,sort&compress}



\usepackage{lineno} 
\allowdisplaybreaks 
\usepackage{epstopdf} 
\usepackage{pgf,tikz}
\usepackage{tikz}
\usetikzlibrary{arrows,shapes,snakes,shadows,positioning,automata,patterns}
\usetikzlibrary{trees,decorations.pathmorphing,decorations.markings}
\usetikzlibrary{backgrounds}

\usepackage[
            pdfstartview=FitH,
            CJKbookmarks=true,
            bookmarksnumbered=true,
            bookmarksopen=true,
            colorlinks, 
            pdfborder=001,   
            linkcolor=blue,
            anchorcolor=blue,
            citecolor=blue
            ]{hyperref}

\newtheorem{rem}{Remark}
\newtheorem{prop}{Proposition}
\newtheorem{thm}{Theorem}
\newtheorem{cor}{Corollary}
\newtheorem{lem}{Lemma}
\newtheorem{ass}{Assumption}

\newcommand{\R}{\mathbb{R}}

\newcommand{\F}{\mathscr{F}}
\newcommand{\W}{\mathcal{W}}

\newcommand{\T}{\ensuremath{\textit{T}}}

\renewcommand{\P}{\ensuremath{\mathbb{P}}} 
\newcommand{\E}{\ensuremath{\mathbb{E}}} 
\renewcommand{\O}{\mathcal{O}}

\DeclareMathOperator*{\col}{col}

\usepackage{algorithm}
\usepackage{algpseudocode}

\journal{Automatica}

\begin{document}
\captionsetup{font={small}}
	
\begin{frontmatter}

\title{Distributed First-Order Nash Equilibrium Seeking in Online Nonconvex Games under Heavy-Tailed Noise\tnoteref{label1}}

\author[add1]{Kaixin Du}\ead{dukx@cuhk.edu.cn}
\author[add1]{Ming Yan}\ead{yanming@cuhk.edu.cn}
\author[add1]{Shi Pu}\ead{pushi@cuhk.edu.cn}
\author[add2,add3,add4]{Min Meng\corref{label2}}\ead{mengmin@tongji.edu.cn}

\address[add1]{{School of Data Science, The Chinese University of Hong Kong, Shenzhen 518172, China.}} 
\address[add2]{{Shanghai Research Institute for Intelligent Autonomous Systems, Tongji University, Shanghai 200092, China}}   \vspace{-0.2cm}    
\address[add3]{{Department of Control Science and Engineering, College of Electronics and Information Engineering, Tongji University, Shanghai 201804, China}} 
\address[add4]{{State Key Laboratory of Autonomous Intelligent Unmanned System, Tongji University, Shanghai, China}}  
%
%

\tnotetext[label1]{This work was  supported by National Science and Technology Major Project under grant 2022ZD0119702 and National Natural Science Foundation of China under grant 62473293.}
\cortext[label2]{Corresponding author.}

\begin{abstract}
	We study the cost of incomplete action information in online noncooperative games with heavy-tailed stochastic gradient feedback. Each player has a smooth, possibly nonconvex, time-varying cost, queries its own gradient at local estimates of the other players' actions, and communicates over a fixed connected graph. The noise is conditionally unbiased and has a uniformly bounded conditional $p$th moment for some $p\in(1,2]$. A clipped projected-gradient method uses one oracle sample and one action-estimation step per round. We establish high-probability bounds for realized static linearized regret and separate the action-estimation contribution from the remaining stochastic terms. When $p$ is known, the overall bound has order $T^{1/p}$ up to a confidence factor. For a fixed graph and confidence level, the action-estimation contribution is bounded by a term of order $T^{1-1/p}$, with explicit dependence on network contraction. A single schedule, independent of $p$, also yields sublinear regret. Finally, numerical simulations are conducted to validate the theoretical results.
\end{abstract}


\end{frontmatter}

\section{Introduction}
	In noncooperative games, each player aims to minimize their own cost function, which depends on both their action and the actions of other players. Such models arise in a variety of applications, including smart grids~\cite{Saad12} and social networks~\cite{ghaderi2014opinion}. A central solution concept is the Nash equilibrium (NE), at which no player can reduce its cost by unilaterally changing its action. Computing such equilibria becomes challenging when players do not observe the complete action profile and can exchange information only with their communication neighbors.


Distributed NE seeking has been extensively studied using gradient-based updates and consensus mechanisms~\cite{ye2017distributed,Koshal16,Bianchi21,Nguyen25}. These methods combine individual decision updates with local information exchanges to address incomplete information about other players' actions. In this setting, the accuracy of the information available to each player depends on both the communication network and the evolution of the other players' decisions. This interaction is particularly relevant when the game itself changes over time.


Dynamic environments lead to time-varying cost functions and motivate the study of online games, in which players choose their actions before receiving feedback about the current costs. Duvocelle et al.~\cite{duvocelle2023multiagent} studied mirror-descent learning in time-varying games with gradient and payoff feedback and established equilibrium convergence and tracking guarantees under suitable conditions. Distributed online methods have also been developed for games with coupled constraints, using gradient-based~\cite{lu21online} and bandit-feedback~\cite{meng24ban} schemes. For nonconvex online games, first-order static-regret criteria have been considered in multi-cluster settings~\cite{xunonconvex,odeyom25noncon}. These developments provide different ways to assess online decisions, with the appropriate guarantee depending on the game structure, the available feedback, and the chosen benchmark.


Stochastic feedback introduces an additional source of uncertainty into online learning. Bounds in expectation describe performance averaged over the randomness of the feedback, whereas high-probability bounds control the performance of a realized trajectory at a prescribed confidence level. In this direction, Lu~\cite{lu24SGD} developed an online distributed stochastic mirror-descent algorithm with leader-following action estimation and established high-probability dynamic-regret bounds under sub-Gaussian noise. Du and Meng~\cite{du2025distributed} considered online stochastic aggregative games with coupled constraints and obtained high-probability regret and constraint-violation bounds under light-tailed feedback assumptions. Extending such analyses to weaker moment assumptions requires controlling stochastic fluctuations that are not covered by sub-Gaussian concentration arguments.

Heavy-tailed noise provides a model for gradient observations that occasionally exhibit large deviations. In particular, a finite conditional $p$th-moment assumption with $p\in(1,2)$ permits noise with infinite variance. Gradient clipping limits the effect of an extreme sample on an update, although it also introduces bias that must be accounted for in the analysis. Gorbunov et al.~\cite{gorbunov2022clipped} established high-probability convergence bounds for clipped stochastic methods applied to variational inequalities with heavy-tailed noise. For distributed stochastic games, Sun et al.~\cite{sun2025distributed} combined projected-gradient updates with clipping under partial decision information and proved almost-sure and mean-square equilibrium convergence. Their results concern time-invariant games, while the present work studies finite-time performance when costs vary online.

Related progress has also been made in heavy-tailed online optimization. Zhang and Cutkosky~\cite{zhang2022parameter} established high-probability regret bounds that hold simultaneously over all comparators, with $T^{1/p}$ horizon dependence up to logarithmic factors. Liu~\cite{liu2026oco} showed that classical methods can attain expected fixed-comparator regret bounds on bounded domains without clipping, including a tuning that does not require knowledge of $p$. In cooperative distributed settings, Yang et al.~\cite{yang2025clipped} and Xu et al.~\cite{xu2026mixed} obtained high-probability guarantees for online optimization and stochastic mixed-equilibrium problems, respectively. 
These results motivate a further question: can sublinear high-probability regret be guaranteed for online nonconvex games under finite-$p$th-moment gradient noise and incomplete action information about other players' actions? 
Nonconvexity precludes standard convexity-based cost-regret arguments, while heavy-tailed noise calls for refined stochastic analysis to control large gradient fluctuations under a weak $p$th-moment assumption. Moreover, bounds for direct gradient feedback do not, by themselves, control the discrepancy between gradients evaluated at the estimated and actual action profiles.

This paper studies distributed online games with smooth, possibly nonconvex cost functions and conditionally unbiased gradient noise having a uniformly bounded conditional $p$-th moment, where $p\in(1,2]$. Each player obtains a stochastic partial-gradient sample evaluated at its own action and its local estimates of the other players' actions, and exchanges information over a fixed connected graph. Building on the action-estimation and clipping mechanisms in~\cite{lu24SGD,sun2025distributed}, the method combines a clipped projected-gradient update with one leader-following action-estimation step per round. The analysis must control for both clipping bias and the error arising from evaluating gradients at estimated action profiles. These errors interact because the clipped updates also shift the actions the network estimates.

Following the first-order static-regret criterion used in nonconvex online games~\cite{xunonconvex,odeyom25noncon}, we evaluate performance through realized static linearized regret. Each player compares its accumulated linearized losses with those of the best fixed action chosen in hindsight. This criterion focuses on cumulative first-order performance and permits analysis without convexity, monotonicity, or a temporal-variation bound. These features are tied to the chosen static benchmark; the resulting guarantee does not imply tracking of the stagewise NEs or sublinear regret with respect to the original nonconvex costs. Table~\ref{tab:comparison} provides a detailed comparison with the most closely related works on distributed equilibrium seeking, and the main contributions of this work are summarized as follows.

\begin{table*}[t]
	\centering
	\caption{Comparison with related works on distributed equilibrium seeking.}
	\label{tab:comparison}
	
	\renewcommand{\arraystretch}{1.25}
	\setlength{\tabcolsep}{2pt}
	\footnotesize
	
	\begin{tabular}{
			C{1.25cm}
			C{1.00cm}
			C{2.70cm}
			C{1.85cm}
			C{2.55cm}
			C{7.45cm}
		}
		\toprule
		Reference
		& Online
		& Setup
		& Noise
		& Metric
		& Rate
		\\
		\midrule
		
		\cite{xunonconvex}
		& $\checkmark$
		& Nonconvex
		& No
		& Static first-order NE regret
		& $\mathcal{O}(\sqrt{T})$
		\\
		\midrule
		
		\raisebox{-1.2ex}{\cite{lu24SGD}}
		& \raisebox{-1.2ex}{$\checkmark$}
		& \raisebox{-1.2ex}{%
			\parbox[c]{2.70cm}{\centering
				Strongly monotone\\
				pseudo-gradient}}
		& \raisebox{-1.2ex}{Light-tailed}
		& \raisebox{-1.2ex}{Dynamic regret}
		&
		\begin{tabular}[c]{@{}c@{}}
			$\mathcal{O}\!\left(
			T^{\frac{1-a}{2}}
			+
			T^{\frac{1+2a}{2}}\sqrt{1+\Psi_T}
			+
			T^{\frac{1+a}{2}}
			\sqrt{\ln\frac{1}{\delta}}
			\right)$,
			\\
			where $0<a<1/2$
		\end{tabular}
		\\
		\midrule
		
		\cite{sun2025distributed}
		& $\times$
		& Strongly monotone pseudo-gradient
		& Heavy-tailed
		& NE convergence
		& Asymptotic (almost sure/mean square)
		\\
		\midrule
		
		\raisebox{-1.0ex}{\cite{xu2026mixed}}
		& \raisebox{-1.0ex}{$\checkmark$}
&\parbox[c]{2.70cm}{\centering
	Strict\\
	monotonity-like}
		& \raisebox{-1.0ex}{Heavy-tailed}
		& \raisebox{-1.0ex}{Dynamic regret}
		&
		\begin{tabular}[c]{@{}c@{}}
			$\mathcal{O}\!\left(
			T^{1+b-bp}
			+
			T^{1+2b-a}
			+
			T^{2a}\ln\frac{1}{\delta}
			+
			T^{2a}(1+\Psi_T)
			\right)$, 
			\\
			where $0<a<1/2$, $0<b<a/2$, and 
			$p$ is unknown
		\end{tabular}
		\\
		\midrule
		
		\raisebox{-1.4ex}{This work}
		& \raisebox{-1.4ex}{$\checkmark$}
		& \raisebox{-1.4ex}{Nonconvex}
		& \raisebox{-1.4ex}{Heavy-tailed}
		& \raisebox{-1.4ex}{%
			\parbox[c]{2.55cm}{\centering
				Static first-order NE regret}}
		&
		{\renewcommand{\arraystretch}{1.45}
			\begin{tabular}[c]{@{}c@{}}
				Known $p$:
				$\mathcal{O}\!\left(
				T^{1/p}\ln\frac{e}{\delta}
				\right)$
				\\
				\hline
				Unknown $p$:
				$\mathcal{O}\!\left(
				T^{\frac{3-p}{2}}
				+
				\sqrt{T}\ln\frac{e}{\delta}
				\right)$
		\end{tabular}}
		\\
		\bottomrule
	\end{tabular}
	
	\vspace{1mm}
	
	\begin{minipage}{0.98\textwidth}
		\footnotesize
		\emph{Notes:} \cite{xu2026mixed} considered the more general mixed equilibrium problem, which encompasses noncooperative games as a special case.
		Strong monotonicity of the pseudo-gradient implies strong convexity of each player's cost in its own decision, while the strict monotonicity-like condition reduces to strict monotonicity of the pseudo-gradient and hence implies strict convexity. 
		$\Psi_T$ denotes the path variation of the time-varying solution sequence. 
		Moreover, \cite{xu2026mixed} required prior knowledge of a gradient bound for clipping, which corresponds to a bound on the pseudo-gradient under the game specialization, while its regularity assumptions further involved the Jacobian of the pseudo-gradient.
		$p\in(1,2]$ denotes the moment parameter of the heavy-tailed noise. $\delta\in(0,1)$ denotes the failure probability in the high-probability bounds.
	\end{minipage}
	
\end{table*}

\begin{itemize}
	\item[i)] We establish finite-time, high-probability bounds for realized static linearized regret in distributed online games under a conditional finite-$p$th-moment noise assumption. The analysis jointly controls projected-update terms, clipping bias, stochastic fluctuations, and action-estimation error, while keeping the bounds uniform over the fixed comparator chosen in hindsight. The implementation uses one local gradient sample and one exchange of estimate vectors per round.
	
	
	\item[ii)] We explicitly separate the action-estimation contribution from the remaining regret terms. With $\alpha_t=t^{-1/p}$ and $\lambda_t=t^{1/p}$, this contribution is bounded by a term of order $T^{1-1/p}$ for fixed problem data, initialization, graph, and confidence level, with an explicit factor $(1-\beta)^{-1}$ determined by network contraction. It is lower order than the overall $T^{1/p}$ bound when $1<p<2$; at $p=2$, the two powers coincide. Thus, one action-estimation step per round preserves the horizon exponent obtained by the corresponding analysis with gradient samples evaluated at the actual joint action.
	
	\item[iii)] We provide stepsize and clipping schedules with and without knowledge of $p$. When $p$ is known, the choice $\alpha_t=t^{-1/p}$ and $\lambda_t=t^{1/p}$ yields
	\[
	\mathcal R_i(T)\leq\mathcal O\!\left(T^{1/p}\ln\frac e\delta\right)
	\]
	with probability at least $1-\delta$. Without knowledge of $p$, the common choice $\alpha_t=t^{-1/2}$ and $\lambda_t=t^{1/2}$ gives
	\[
	\mathcal R_i(T)\leq\mathcal O\!\left(
	T^{(3-p)/2}+\sqrt T\ln\frac e\delta
	\right)
	\]
	with the same confidence. Both schedules are independent of the horizon and the confidence level. The second provides a simple tuning option with a slower proven horizon rate when $1<p<2$. 
	The horizon-independent updates also yield simultaneous-horizon bounds and almost-sure no-regret guarantees.

\end{itemize}

Section~\ref{sec2} specifies the game, oracle access, and performance criterion. Section~\ref{sec3} presents the algorithm, regret bounds, and the explicit action-estimation contribution. Section~\ref{sec:4} contains the numerical example, and Section~\ref{sec:5} concludes. Technical proofs are collected in the appendix.


\emph{Notation:} For a positive integer $m$, let $[m]:=\{1,\ldots,m\}$.
The symbols $\langle\cdot,\cdot\rangle$ and $\|\cdot\|$ denote the Euclidean inner product and norm; $\|\cdot\|_2$ denotes the induced matrix norm. The operator $\col$ stacks its arguments into a column vector. The vector $\mathbf1_m$ has all entries equal to one, $I_m$ is the identity matrix, and $\otimes$ denotes the Kronecker product. For a nonempty closed convex set $S$, $\Pi_S$ denotes Euclidean projection onto $S$. Expectations and probabilities are denoted by $\E$ and $\P$. The expression $A(T,\delta)\leq\O(B(T,\delta))$ denotes a one-sided upper bound with a constant independent of $T$ and $\delta$.


\section{Problem Formulation}\label{sec2}
\subsection{Online game and local information}
Consider $N\geq2$ players with action sets $X_i\subseteq\R^d$ and joint action set $X:=\prod_{i=1}^N X_i$. At round $t$, player $i$ selects $x_{i,t}\in X_i$ before receiving feedback about its current cost $f_{i,t}$. Its stage problem is
\begin{align}\label{prob-game-i}
	\min_{x_i\in X_i}\ f_{i,t}(x_i,x_{-i,t}),\qquad i\in[N],
\end{align}
where $x_t:=\col\{x_{i,t}\}_{i\in[N]}$ and $x_{-i,t}:=\col\{x_{j,t}\}_{j\ne i}$. The function $f_{i,t}$ may be nonconvex in $x_i$.


Player $i$ knows its own feasible set and can query a stochastic partial gradient of its own cost. It does not observe the full joint action. Instead, it maintains an estimate $x_{ij,t}$ of each other player's action, with $x_{ii,t}=x_{i,t}$ and $\mathbf{x}_{-i,t}:=\col\{x_{ij,t}\}_{j\ne i}$. After choosing its action, it receives one gradient sample at the query profile $(x_{i,t},\mathbf{x}_{-i,t})$ and exchanges action estimates with its communication neighbors. This query-oracle model requires gradient feedback at specified, possibly unrealized opponent profiles. It differs from feedback restricted to the realized joint action and from payoff-only feedback.


Communication takes place over a fixed undirected graph $\mathcal G=(\mathcal V,\mathcal E)$, with $\mathcal V=[N]$. Let $\mathcal N_i:=\{j:(i,j)\in\mathcal E\}\cup\{i\}$ and let $\W=[w_{ij}]$ be the communication matrix.
\begin{ass}\label{ass:network}
	The graph $\mathcal G$ is connected. The matrix $\W$ is nonnegative and symmetric, and has positive diagonal entries. $\W\mathbf1_N=\mathbf1_N$, and, for $i\ne j$, $w_{ij}>0$ if and only if $(i,j)\in\mathcal E$.
\end{ass}
Define
\[
\beta:=\left\|\W-\frac{\mathbf1_N\mathbf1_N^\top}{N}\right\|_2<1. 
\]


\subsection{Regularity and stochastic feedback}
All initial actions and estimates are deterministic. To specify the domain on which the oracle and regularity assumptions are needed, define
\begin{align*}
	\mathcal{C}_j &:=\operatorname{conv}\bigl(X_j\cup\{x_{ij,1}:i\ne j\}\bigr),\notag\\
	D_i&:=X_i\times\prod_{j\ne i}\mathcal{C}_j.
\end{align*}
Here $\operatorname{conv}$ denotes the convex hull. The consensus update below keeps every estimate of player $j$ in $\mathcal{C}_j$. These sets are used only in the analysis; a player need not know its opponents' feasible sets to initialize its estimates.

\begin{ass}\label{ass:set}
	\begin{itemize}
		\item[i)] Each $X_i$ is nonempty, compact, and convex.
		\item[ii)] Each $f_{i,t}$ is continuously differentiable on a neighborhood of $D_i$. There exist constants $M>0$ and $L_i>0$, independent of $t$, such that
		\begin{align*}
			\|\nabla_i f_{i,t}(x)\|&\leq M,\qquad x\in X,\\
			\|\nabla_i f_{i,t}(z)-\nabla_i f_{i,t}(z')\|
			&\leq L_i\|z-z'\|,\qquad z,z'\in D_i,
		\end{align*}
		where $\nabla_if_{i,t}(x):=\frac{\partial f_{i,t}(x_i, x_{-i})}{\partial x_i}$.
	\end{itemize}
\end{ass}
The constants are uniform over time, but smoothness is required only on the compact query domains, not on all of $\R^{Nd}$. Neither convexity of the costs nor monotonicity of the game pseudogradient is assumed. Compactness gives a constant $B>0$ such that
\begin{align*}
	\|x_i\|\leq B,\qquad x_i\in X_i,\quad i\in[N].
\end{align*}



Let $\xi_{i,t}$ denote the oracle randomness and define the information available before round $t$ by
\[
\F_t:=\sigma\{\xi_{i,s}:i\in[N],\ 1\leq s<t\},\qquad t\geq1,
\]
with $\F_1=\{\emptyset,\Omega\}$. Actions and query profiles at round $t$ are $\F_t$-measurable. The oracle returns $g_{i,t}(z_t,\xi_{i,t})$ at an admissible query $z_t$.
\begin{ass}\label{ass:Fi}
	For every $i\in[N]$, $t\geq1$, and $\F_t$-measurable query $z_t\in D_i$, almost surely,
	\begin{align*}
		\E[g_{i,t}(z_t,\xi_{i,t})\mid\F_t]&=\nabla_i f_{i,t}(z_t),\\
		\E[\|g_{i,t}(z_t,\xi_{i,t})-\nabla_i f_{i,t}(z_t)\|^p\mid\F_t]
		&\leq\nu^p,
	\end{align*}
	for constants $p\in(1,2]$ and $\nu>0$, uniform over players, rounds, and admissible queries.
\end{ass}
We call $p$ a moment parameter. It need not equal a distribution's exact tail index. For $1<p<2$, the assumption permits infinite variance; for $p=2$, it becomes a bounded conditional variance assumption. For example, centered Student-$t$ noise with $\kappa>1$ degrees of freedom has a finite $p$th moment when $1<p<\kappa$, provided its scale is uniformly bounded. No independence across players is required beyond the stated conditional assumptions.



\subsection{Performance criterion and its interpretation}
Following the first-order static-regret criterion used in online nonconvex games~\cite{xunonconvex,odeyom25noncon}, define player $i$'s realized static linearized regret
\begin{align}\label{def:reg}
	\mathcal R_i(T):=\max_{u_i\in X_i}\sum_{t=1}^T
	\langle\nabla_i f_{i,t}(x_t),x_{i,t}-u_i\rangle.
\end{align}
Equivalently, this is static regret for the realized linear losses $\ell_{i,t}(u_i):=\langle\nabla_i f_{i,t}(x_t),u_i\rangle$. The comparator is one fixed action selected in hindsight, and the maximum is taken inside the random performance measure. Negative values are possible because the sequence of played actions can outperform every fixed action on these linear losses. We use ``sublinear regret'' in the one-sided sense of a sublinear upper bound. The corresponding asymptotic criterion is $\limsup_{T\to\infty}\mathcal R_i(T)/T\leq0$, with the probabilistic mode stated explicitly.

The connection to game stationarity is first order. A first-order Nash equilibrium, also called a stationary Nash profile here, satisfies
\begin{align*}
	\langle\nabla_i f_{i,t}(x_t^*),x_{i,t}^*-u_i\rangle\leq0,
	\quad u_i\in X_i,\ i\in[N].
\end{align*}
This condition is necessary for a Nash equilibrium and is sufficient when every $f_{i,t}(\cdot,x_{-i,t}^*)$ is convex. In the nonconvex case, it need not identify a local or global best response.

The guarantee in this paper concerns \eqref{def:reg}. It does not imply a bound on the sum of instantaneous stationarity gaps, since
\[
\mathcal R_i(T)\leq\sum_{t=1}^T\max_{u_i\in X_i}
\langle\nabla_i f_{i,t}(x_t),x_{i,t}-u_i\rangle,
\]
and the converse implication does not hold. Nor does it alone imply equilibrium tracking or sublinear regret in the original nonconvex costs. In the convex special case, the first-order convexity inequality does yield
\begin{align*}
	&\sum_{t=1}^T f_{i,t}(x_t)
	-\min_{u_i\in X_i}\sum_{t=1}^T f_{i,t}(u_i,x_{-i,t})
	\leq\mathcal R_i(T).
\end{align*}

\section{Algorithm and Regret Guarantees}\label{sec3}
\subsection{Distributed clipped projected gradient}

For $\lambda>0$, define the clipping operator by
\[
\operatorname{clip}_{\lambda}(v):=
\begin{cases}
	v,&\|v\|\leq\lambda,\\
	\lambda v/\|v\|,&\|v\|>\lambda.
\end{cases}
\]
This definition includes $\operatorname{clip}_{\lambda}(0)=0$. Throughout the analysis, use the notation
\begin{align}\label{eq:gradient-notation}
	g_{i,t}&:=g_{i,t}(x_{i,t},\mathbf{x}_{-i,t},\xi_{i,t}),\notag\\
	\widehat g_{i,t}&:=\operatorname{clip}_{\lambda_t}(g_{i,t}),\qquad
	h_{i,t}:=\nabla_i f_{i,t}(x_{i,t},\mathbf{x}_{-i,t}).
\end{align}


\begin{algorithm}[!ht]
	\caption{Distributed Online Clipped Projected Gradient}\label{alg:primaldual}
	\textbf{Input:} Matrix $\W$ satisfying Assumption~\ref{ass:network}; nonincreasing stepsizes $\alpha_t$ and nondecreasing thresholds $\lambda_t$.
	
	\textbf{Initialization:} Each player $i$ chooses $x_{i,1}\in X_i$ and $x_{ij,1}\in\R^d$ for $j\ne i$. Set $x_{ii,1}=x_{i,1}$.
	
	\textbf{Round $t\geq1$:} Each player $i$ receives one stochastic gradient at $(x_{i,t},\mathbf{x}_{-i,t})$ and forms $\widehat g_{i,t}$ as in \eqref{eq:gradient-notation}. After exchanging the current estimates with its neighbors, it updates
	\begin{subequations}\label{alg:dist}
		\begin{align}
			x_{ij,t+1}&=\sum_{h\in\mathcal N_i\setminus\{j\}}w_{ih}x_{hj,t}
			+w_{ij}x_{j,t},\quad j\ne i,\label{alg:1}\\
			x_{i,t+1}&=\Pi_{X_i}[x_{i,t}-\alpha_t\widehat g_{i,t}],\label{alg:3}
		\end{align}
	\end{subequations}
	and sets $x_{ii,t+1}=x_{i,t+1}$.
\end{algorithm}

	
	

Clipping limits the effect of an extreme gradient sample, while the threshold grows to reduce the resulting bias. The action-estimation update follows the leader-following construction used in online games~\cite{lu24SGD}: player $j$ supplies its own action as the reference for estimating that action \cite{hong2006tracking}. The combination of projection and clipping also builds on distributed heavy-tailed game methods~\cite{sun2025distributed}. Each round uses one local oracle sample and one exchange of estimate vectors with communication neighbors. No batch size, horizon, or confidence level is used in the updates. The full estimate vector stored and communicated by each player has $Nd$ coordinates.

The analysis must control both clipping bias and the discrepancy between $h_{i,t}$ and the gradient at the actual profile $x_t$. These errors are coupled because clipped updates also move the actions being estimated. The results below quantify this interaction while keeping the hindsight comparator inside the probability statement.

\subsection{High-probability linearized-regret bounds}
We first establish a master high-probability regret bound for general stepsizes and clipping thresholds, which serves as the basis for the subsequent regret results. Let
\[
\begin{aligned}
	c&:=\max_{i\ne j}\|x_{ij,1}-x_{j,1}\|,\\
	K_p&:=2^{p-1}(\tilde M^p+\nu^p),
\end{aligned}
\]
where $\tilde M$ is the uniform gradient bound; see Lemma 2 in  \ref{proof:estimate-bound}.
\begin{lem}\label{lem:reg-hp}
	Under Assumptions~\ref{ass:network}--\ref{ass:Fi}, for any $i\in[N]$ and
	$\delta\in(0,1)$, the iterates of Algorithm~\ref{alg:primaldual} satisfy,
	with probability at least $1-\delta$,
	\begin{align}\label{lem-reg-hp}
		&\mathcal R_i(T)
		\leq\frac{2B^2}{\alpha_T}
		+\frac{K_p}{2}\sum_{t=1}^T\alpha_t\lambda_t^{2-p}
		+2BK_p\sum_{t=1}^T\lambda_t^{1-p}\notag\\
		&\quad+\frac{2BL_iN(N-1)^{3/2}}{1-\beta}
		\Bigg(c+K_p^{1/p}\sum_{t=1}^{T-1}\alpha_t\notag\\
		&\quad+\sqrt{2K_p\ln\frac{4N}\delta
			\sum_{t=1}^{T-1}\alpha_t^2\lambda_t^{2-p}}+\frac23\ln\frac{4N}\delta
		\max_{t\in[T-1]}\{\alpha_t\lambda_t\}\Bigg)\notag\\
		&\quad+\frac12\sqrt{2K_p\ln\frac4\delta
			\sum_{t=1}^T\alpha_t^2\lambda_t^{4-p}}
		+\frac13\ln\frac4\delta
		\max_{t\in[T]}\{\alpha_t\lambda_t^2\}\notag\\
		&\quad+B\sqrt{2K_p\sum_{t=1}^T\lambda_t^{2-p}}
		\left(\sqrt{\ln\frac4\delta}
		+\sqrt{d\ln\frac{8d}\delta}\right)\notag\\
		&\quad+\frac{4B}{3}\lambda_T
		\left(\ln\frac4\delta+\sqrt d\ln\frac{8d}\delta\right).
	\end{align}
\end{lem}
\begin{proof}
	See \ref{proof:reg-hp}.
\end{proof}

The following theorem allows the stepsize and clipping threshold to be
chosen independently. All constants in this subsection may depend on
the problem data, the initialization, $p$, $a$, and $b$, but are independent
of the horizon $T$ and the failure probability $\delta$.

\begin{thm}\label{thm:reg-hp-general}
	Suppose Assumptions~\ref{ass:network}--\ref{ass:Fi} hold. In Algorithm~\ref{alg:primaldual}, choose $\alpha_t=t^{-a}$ and $\lambda_t=t^b$, where
	\[0<a,b<1,\qquad a>b(2-p),\qquad 2b-a<1.\]
	Define
	$
	\gamma:=\max\{a,\,1-a+b(2-p),\,1-b(p-1)\}$, $ \chi:=\max\{b,\,2b-a\}$. 
	Then $0<\gamma,\chi<1$. For every player $i\in[N]$, integer $T\geq2$, and $\delta\in(0,1)$, with probability 
	at least $1-\delta$,
	\begin{equation}\label{def:reg-1}
		\mathcal R_i(T)
		\leq C_i\left(T^\gamma+T^\chi\ln\frac e\delta\right),
	\end{equation}
	where $C_i>0$ is independent of $T$ and $\delta$.
	In particular, setting
	\[
	\eta:=\max\{a,\,1-a+b(2-p),\,1-b(p-1),\,2b-a\},
	\]
	we have $\eta=\max\{\gamma,\chi\}<1$ and, on the same event,
	\[
	\mathcal R_i(T)\leq2C_iT^\eta\ln\frac e\delta.
	\]
\end{thm}
\begin{proof}
	See \ref{proof:reg-hp-general}.
\end{proof}

Setting $a=b=r\in(0,1)$ gives the transparent tradeoff
$\eta=\max\{r,1-r(p-1)\}$. The first term reflects the cost of
decreasing the stepsize and increasing the clipping threshold, whereas
the second includes the accumulated clipping bias. Balancing them yields
the following tuning when $p$ is known.

\begin{cor}\label{cor:reg-hp-known}
	Under the assumptions of Theorem \ref{thm:reg-hp-general}, choose
	$\alpha_t=t^{-1/p}$ and $\lambda_t=t^{1/p}$. For every $i\in[N]$,
	$T\geq2$, and $\delta\in(0,1)$, with probability at least $1-\delta$,
	\begin{equation}\label{cor-reg-known}
		\mathcal R_i(T)\leq 2C_i T^{1/p}\ln\frac{e}{\delta}.
	\end{equation}
\end{cor}
\begin{proof}
	Substitute $a=b=1/p$ into \eqref{def:reg-1} in Theorem \ref{thm:reg-hp-general}.
	All four terms defining $\eta$ are then equal to $1/p$.
\end{proof}

\begin{rem}
	Corollary \ref{cor:reg-hp-known} shows how the admissible moment order \(p\) affects the horizon exponent. A larger \(p\) yields a smaller exponent \(1/p\), although the constants also depend on \(p\) and the corresponding moment bound. For \(p=2\), the regret is bounded by \(O(\sqrt{T}\ln(e/\delta))\) under a bounded conditional variance assumption.
\end{rem}



The algorithm can also be tuned without knowing $p$. The next bound keeps the deterministic and confidence-dependent terms separate. 
\begin{cor}\label{cor:reg-hp-unknown}
	Under the assumptions of Theorem~\ref{thm:reg-hp-general},
	choose $\alpha_t=t^{-1/2}$ and $\lambda_t=t^{1/2}$.
	For every $i\in[N]$, integer $T\geq2$, and $\delta\in(0,1)$,
	with probability at least $1-\delta$,
	\begin{equation}\label{cor-reg-unknown}
		\mathcal R_i(T)
		\leq C_i\left(
		T^{(3-p)/2}+\sqrt T\ln\frac e\delta
		\right).
	\end{equation}
	The tuning is independent of $p$, although the bound and its
	constant depends on the moment order in Assumption~\ref{ass:Fi}.
\end{cor}

\begin{proof}
	For $a=b=1/2$, the exponents in
	Theorem~\ref{thm:reg-hp-general} satisfy
	$
	\gamma=\frac{3-p}{2},\ \chi=\frac12
	$. 
	Substitution into \eqref{def:reg-1} proves the claim.
\end{proof}



\subsection{Cost of incomplete action information}
\label{sec:network-cost}
To investigate the impact of network connectivity on the algorithm's performance, the following proposition quantifies the cost of incomplete action information and explicitly characterizes its dependence on the network factor $\beta$. Define
\[
\begin{aligned}
	\Gamma_i:=\frac{2BL_iN(N-1)^{3/2}}{1-\beta}. 
\end{aligned}
\] 

\begin{prop}\label{prop:network-cost}
	Under the assumptions of Theorem~\ref{thm:reg-hp-general}, choose $\alpha_t=t^{-1/p}$ and $\lambda_t=t^{1/p}$. For every $i\in[N]$, $T\geq2$, and $\delta\in(0,1)$, with probability at least $1-\delta$,
	\begin{align}\label{eq:network-cost}
		\mathcal R_i(T)
		&\leq C_{\mathrm{loc}}T^{1/p}\ln\frac{8d}{\delta}+\Gamma_i\Bigg(c
		+\frac{pK_p^{1/p}}{p-1}T^{1-1/p}\notag\\
		&\qquad+\sqrt{2K_p\ln\frac{4N}{\delta}(1+\ln T)}
		+\frac23\ln\frac{4N}{\delta}\Bigg),
	\end{align}
	where $C_{\mathrm{loc}}>0$ depends only on $B$, $K_p$, $p$, and $d$. In particular, $C_{\mathrm{loc}}$ is independent of $\mathcal W$.
\end{prop}

\begin{proof}
	See \ref{proof:network-cost}.
\end{proof}
For fixed problem data, initialization, communication graph, and confidence level, the action-estimation contribution to the upper bound is $T^{1-1/p}$, with an additional \(\mathcal{O}(\sqrt{\ln T})\) term. It is lower order than $T^{1/p}$ when $1<p<2$. 
If the oracle is instead queried at the actual joint action, the action-estimation term vanishes in the regret decomposition, and the remaining clipped-gradient analysis has the same $T^{1/p}$ horizon exponent. Hence, the bound shows that one action-estimation step per round preserves this exponent for a fixed connected graph. The factor $(1-\beta)^{-1}$ in $\Gamma_i$ makes the effect of slow information propagation explicit and can still be large. This is a separation of terms in an upper bound, not an identity comparing the regrets of two algorithms along different trajectories. 

\subsection{Proof outline: separating the error sources}
The proof uses a pathwise decomposition of online linearized regret. The projected-update and comparator-uniform concentration arguments are standard ingredients; the action-estimation bound connects them to the local-query game model. Define the centered clipped feedback
\[
Z_{i,t}:=\widehat g_{i,t}-\E[\widehat g_{i,t}\mid\F_t].
\]
Lemma~\ref{lem:clip} bounds the clipping bias by $K_p\lambda_t^{1-p}$, where $K_p=2^{p-1}(\tilde M^p+\nu^p)$ and $\tilde M$ is the uniform gradient bound in Lemma~\ref{lem:estimate-bound}. Projection and the nonincreasing stepsizes give
\begin{align*}
	\mathcal R_i(T)
	&\leq\underbrace{\frac{2B^2}{\alpha_T}
		+\frac12\sum_{t=1}^T\alpha_t\|\widehat g_{i,t}\|^2}_{\text{projected-update contribution}}\notag\\
	&\quad+\underbrace{2BL_i\sum_{t=1}^T
		\|\mathbf x_{-i,t}-x_{-i,t}\|}_{\text{action-estimation error}}\notag\\
	&\quad+\underbrace{2BK_p\sum_{t=1}^T\lambda_t^{1-p}}_{\text{clipping bias}}\notag\\
	&\quad\underbrace{-\sum_{t=1}^T\langle Z_{i,t},x_{i,t}\rangle
		+B\left\|\sum_{t=1}^T Z_{i,t}\right\|}_{\text{centered stochastic fluctuations}}.
\end{align*}
The last norm controls the fluctuation for every hindsight comparator at once. 

The appendix develops the four terms in order. Bounded query profiles give uniform clipped moments; network contraction controls accumulated action-estimation error; and martingale concentration bounds both the quadratic update term and the centered feedback. Their combination yields the explicit master bound in Lemma~\ref{lem:reg-hp}. Substituting polynomial schedules gives Theorem~\ref{thm:reg-hp-general} and its corollaries; retaining the consensus term separately gives Proposition~\ref{prop:network-cost}.

\section{Numerical Simulation}\label{sec:4}

Consider a dynamic range-based sensor localization problem in $\mathbb{R}^{2}$ with $N$ mobile sensor nodes. At time $t$, the strategy $x_{i,t}\in\mathcal{X}_i$ represents
the position estimate of node $i$, where $\mathcal{X}_i=[x_{\min},x_{\max}]\times [x_{\min},x_{\max}]$ is its local feasible region. 
The interaction among sensors is characterized by a ring graph
$1\leftrightarrow2\leftrightarrow\cdots\leftrightarrow12\leftrightarrow1$. Define
$\mathcal{N}^r_i:=\mathcal{N}_i\setminus\{i\}$, and hence there are two neighbors in $\mathcal{N}^r_i$ for each node $i$.

At each time $t$, node $i$ minimizes the following time-varying local cost function:
\begin{align}\label{eq:localization-cost}
	J_{i,t}(x_{i,t},x_{-i,t})
	=&\sum_{j\in\mathcal{N}^r_i}\left(\|x_{i,t}-x_{j,t}\|^{2}-d_{ij,t}^{2}\right)^{2} \notag\\
	&+\|x_{i,t}-e_{i,t}\|^{2}.
\end{align}
The first term in \eqref{eq:localization-cost} measures the localization accuracy between node $i$ and its neighbors $j\in\mathcal{N}^r_i$. Specifically,  $d_{ij,t}=\|q_{i,t}-q_{j,t}\|$ denotes the true range between node $i$ and its neighbor $j$, and the true position of node $i$ evolves according to
$q_{i,t}=q_{i,0}+r_i
\begin{bmatrix}
	\cos t^{\theta}\\
	\sin t^{\theta}
\end{bmatrix}$, where $q_{i,0}$ is a reference position, $r_i>0$ and $\theta\in(0,1)$ are constants. The second term in \eqref{eq:localization-cost} reflects the deviation from the personal position prior of node $i$. Here, each node also has access to a biased local position prior $e_{i,t}=q_{i,t}+b_{i,t}$, where $b_{i,t}=\sigma_i
\begin{bmatrix}
	\cos t^{\theta}\\
	\sin t^{\theta}
\end{bmatrix}$ denotes the sensing bias with $\sigma_i>0$.

In practical localization systems, measurement errors may be non-Gaussian and heavy-tailed. Student-$t$-based models have therefore been employed in sensor localization to characterize large measurement errors and improve robustness in complex environments \cite{gao25studenttuwb,wang25studenttauv}. Motivated by these observations, we represent the aggregate influence of sensing uncertainty on the first-order information 
available to each node by a heavy-tailed perturbation. 
Specifically, at  $(x_{i,t},\mathbf{x}_{-i,t})$, node $i$ has access only to
$g_{i,t}(x_{i,t},\mathbf{x}_{-i,t},\xi_{i,t})=\nabla_i J_{i,t}(x_{i,t},\mathbf{x}_{-i,t})+\xi_{i,t}$,
where $\xi_{i,t}=\sigma_{\xi}z_{i,t}$ and $z_{i,t}\sim\mathrm{St}({\bf 0},I_2,1.5)$ follows a
two-dimensional Student-$t$ distribution with mean vector ${\bf 0}$, scale matrix $I_2$, and $1.5$ degrees of freedom. This noise model satisfies Assumption \ref{ass:Fi} for any $p\in(1,1.5)$. 
\begin{figure}[!t]
	\centering
	\includegraphics[width=0.93\linewidth]{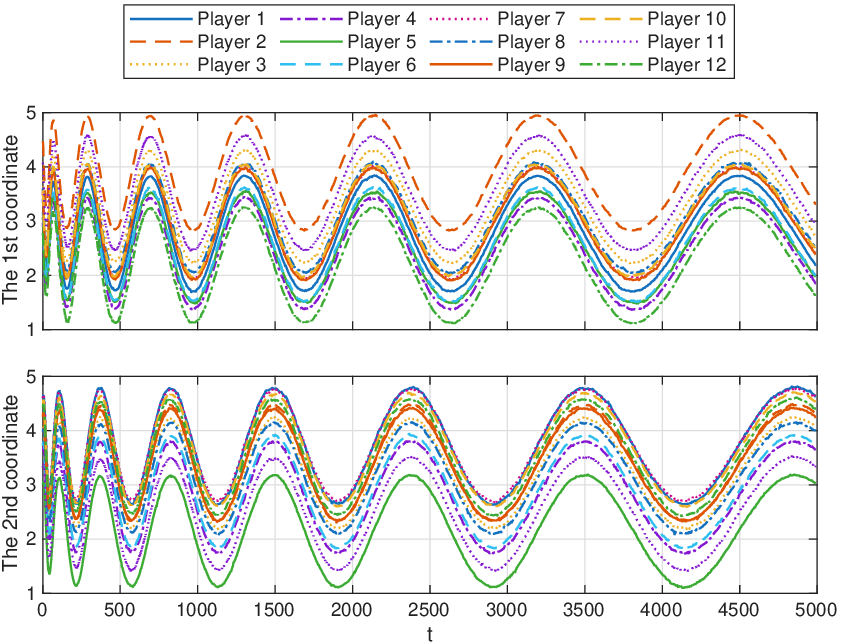}
	\caption{The trajectories of $x_{i,t}$, $i\in[N]$.\label{fig:xt}}
\end{figure}
\begin{figure}[!t]
	\centering
	\subfigure[]{
		\begin{minipage}[b]{\columnwidth}
			\centering
			\includegraphics[width=0.93\linewidth]{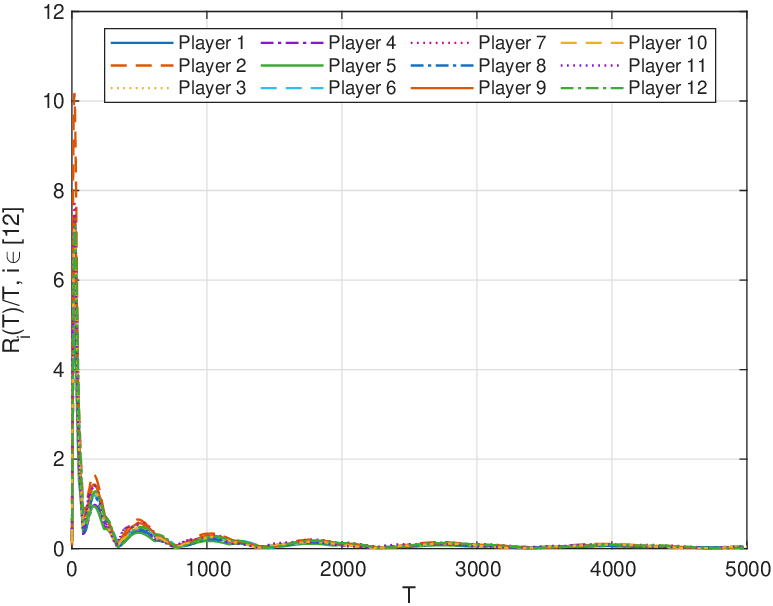}
		\end{minipage}
	}
	\vspace{0mm}
	\subfigure[]{
		\begin{minipage}[b]{\columnwidth}
			\centering
			\includegraphics[width=0.93\linewidth]{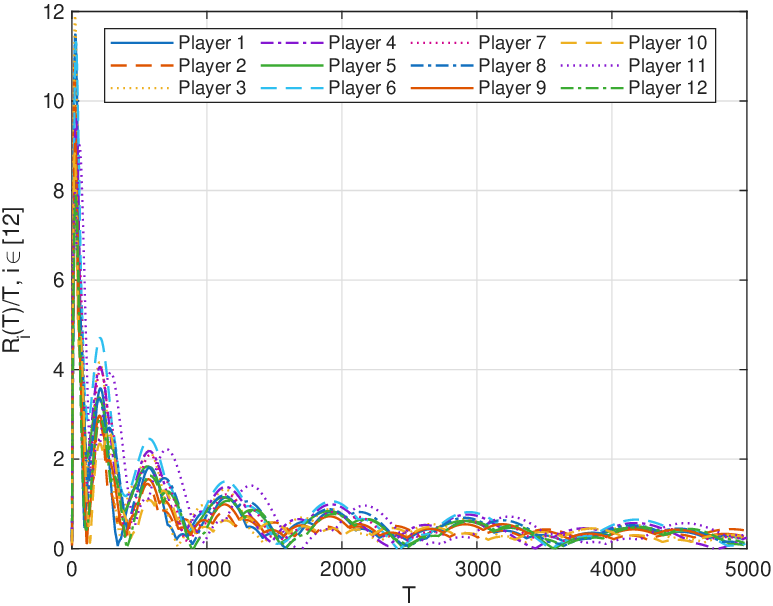}
		\end{minipage}
	}
	\caption{The trajectories of $\mathcal{R}_i(T)/T$, $i\in[N]$:
		(a) Algorithm~\ref{alg:primaldual};
		(b) the algorithm in~\cite{lu21online}.}
	\label{fig:regretcomparison}
\end{figure}
\begin{figure}[!ht]
	\centering
	\subfigure[]{
		\begin{minipage}[b]{\columnwidth}
			\centering
			\includegraphics[width=0.93\linewidth]{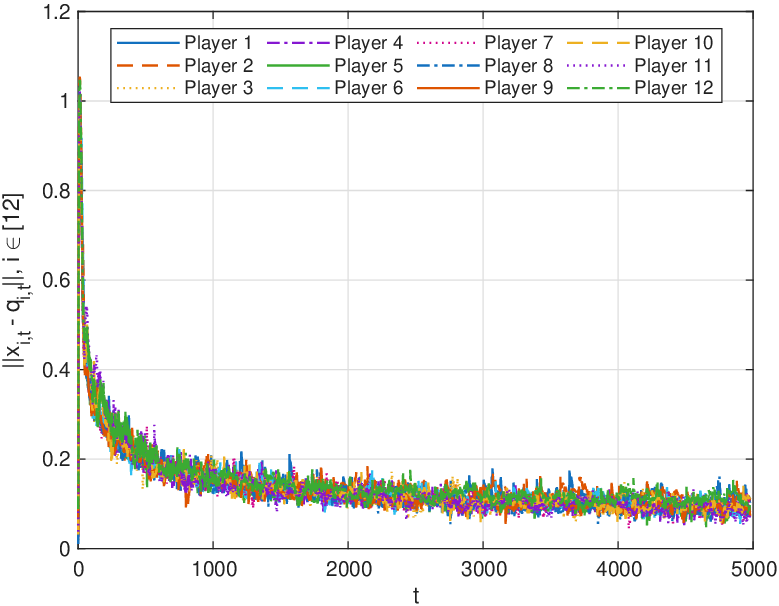}
		\end{minipage}
	}
	\subfigure[]{
		\begin{minipage}[b]{\columnwidth}
			\centering
			\includegraphics[width=0.93\linewidth]{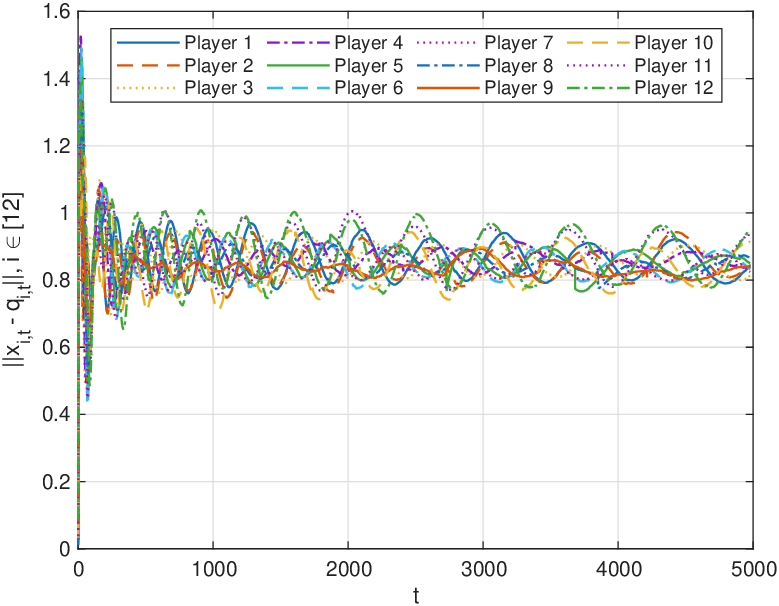}
		\end{minipage}
	}
	\caption{The trajectories of  errors $\|x_{i,t}-q_{i,t}\|$, $i\in[N]$:
		(a) Algorithm~\ref{alg:primaldual};
		(b) the algorithm in~\cite{lu21online}.}
	\label{fig:trackcomparison}
\end{figure}
Set $N=12$, $x_{\min}=0$, $x_{\max}=6$,  $\theta=0.45$, and $\sigma_{\xi}=0.5$. For $i\in[12]$, $r_i=1$, $q_{i,0}$ and $\sigma_i$ are randomly sampled from the uniform
distributions over $[2,4]\times[2,4]$ and $[0.01,0.1]$, respectively. Moreover, choose  $\alpha_t=t^{-0.18}$ and $\lambda_t=t^{0.02}$. 
Since the true sensor positions vary continuously over time, the decision trajectories are not expected to converge to fixed points. Instead,  Fig.~\ref{fig:xt} shows that the trajectories of the two coordinates of $x_{i,t}$ for all nodes evolve consistently with the time-varying localization environment. 
Fig.~\ref{fig:regretcomparison} compares the time-averaged regrets
$\mathcal{R}_i(T)/T$ obtained by Algorithm
\ref{alg:primaldual} and the algorithm in \cite{lu21online}, where the parameters are set to achieve their best observed performance. 
As shown in Fig.~\ref{fig:regretcomparison}(a), the time-averaged regrets of Algorithm \ref{alg:primaldual} exhibit a rapid decay and approximately tend to zero as the time horizon goes on, which is consistent with the sublinear regret guarantee established in Theorem~\ref{thm:reg-hp-general}. Note that this observation concerns the static first-order regret and should not be interpreted as direct convergence to the stagewise NE. 
By contrast, Fig.~\ref{fig:regretcomparison}(b) shows that the method in \cite{lu21online}  retains noticeably larger values of \(R_i(T)/T\) and exhibits more persistent oscillations, indicating greater sensitivity to heavy-tailed stochastic gradient perturbations.   
Fig.~\ref{fig:trackcomparison} further provides a complementary view of the localization performance through the tracking errors $\|x_{i,t}-q_{i,t}\|$. 
Compared to the method in \cite{lu21online}, 
Algorithm \ref{alg:primaldual} yields smaller tracking errors and reduced late-horizon fluctuations for all players, demonstrating better tracking performance.

\section{Conclusion}\label{sec:5}

This paper studied online nonconvex noncooperative games under heavy-tailed stochastic gradient feedback and incomplete action information. We developed a distributed clipped projected-gradient algorithm that combines gradient clipping with action estimation. Under a bounded conditional \(p\)th-moment assumption with \(p\in(1,2]\), we established finite-time high-probability bounds for the realized static linearized regret. When \(p\) is known, the regret admits an \(O(T^{1/p}\ln(e/\delta))\) bound, while the contribution caused by incomplete action information is of order \(T^{1-1/p}\) for fixed problem and network parameters. A parameter schedule independent of \(p\) was also provided to ensure sublinear regret. Numerical simulations on a dynamic sensor localization problem with heavy-tailed perturbations illustrated the theoretical results. Future work will consider stronger online performance criteria and more general time-varying directed communication networks.

\begin{appendices}
	\renewcommand{\thesection}{Appendix~\Alph{section}}
	
	\section{Bounded query profiles}\label{proof:estimate-bound}
	\begin{lem}\label{lem:estimate-bound}
		Under Assumptions~\ref{ass:network} and~\ref{ass:set},~Algorithm~\ref{alg:primaldual} satisfies $x_{ij,t}\in \mathcal{C}_j$ for all $i\ne j$ and $t\geq1$. Moreover, $\|x_{ij,t}\|\leq\tilde B$ and $\|h_{i,t}\|\leq\tilde M$, where
		\begin{align*}
			\tilde B&:=\max\bigl\{B,\max_{i\ne j}\|x_{ij,1}\|\bigr\},\\
			\tilde M&:=M+\max_{i\in[N]}L_i\sqrt{N-1}(B+\tilde B).
		\end{align*}
	\end{lem}
	
	\begin{proof}
		The initial estimate $x_{ij,1}$ belongs to $\mathcal{C}_j$ by definition. If all estimates of player $j$ belong to $\mathcal{C}_j$ at time $t$, then~\eqref{alg:1} is a convex combination of these estimates and $x_{j,t}\in X_j\subseteq \mathcal{C}_j$. Thus $x_{ij,t+1}\in \mathcal{C}_j$. Induction shows $x_{ij,t}\in \mathcal{C}_j$ and $\|x_{ij,t}\|\leq\tilde B$ for all $t$. Every point of $\mathcal{C}_j$ has norm at most $\tilde B$, so $\|\mathbf x_{-i,t}-x_{-i,t}\|\leq\sqrt{N-1}(\tilde B+B).$ Both the estimates $\{x_{ij,t}\}$ and actual profiles $\{x_{j,t}\}$ lie in the domain of the Lipschitz bound in Assumption~\ref{ass:set}. Consequently,
		\begin{align*}
			\|h_{i,t}\| &\leq\|\nabla_i f_{i,t}(x_t)\| +L_i\|\mathbf x_{-i,t}-x_{-i,t}\|\\
			&\leq M+L_i\sqrt{N-1}(\tilde B+B)\leq\tilde M.
		\end{align*}
	\end{proof}

	\section{Clipping moments and bias}\label{proof:clip}
	\begin{lem}\label{lem:clip}
		Under Assumptions~\ref{ass:network}--\ref{ass:Fi}, let $K_p:=2^{p-1}(\tilde M^p+\nu^p)$. For every $i\in[N]$ and $t\geq1$, the following conditional moment and bias bounds hold almost surely.
		\begin{align*}
			\E[\|g_{i,t}\|^p\mid\F_t]&\leq K_p,\\
			\E[\|\widehat g_{i,t}\|\mid\F_t]&\leq K_p^{1/p},\\
			\E[\|\widehat g_{i,t}\|^r\mid\F_t]&\leq K_p\lambda_t^{r-p}, \qquad r\geq p,\\
			\bigl\|\E[\widehat g_{i,t}\mid\F_t]-h_{i,t}\bigr\|  &\leq K_p\lambda_t^{1-p}.
		\end{align*}
	\end{lem}
	\begin{proof}
		The moment Assumption \ref{ass:Fi} and Lemma~\ref{lem:estimate-bound} give
		\begin{align*}
			\E[\|g_{i,t}\|^p\mid\F_t] &\leq2^{p-1}\bigl(\|h_{i,t}\|^p
			+\E[\|g_{i,t}-h_{i,t}\|^p\mid\F_t]\bigr)\\
			&\leq K_p.
		\end{align*}
		Since $\|\widehat g_{i,t}\|\leq\|g_{i,t}\|$, Jensen's inequality proves the first-moment bound of $\widehat g_{i,t}$. For $r\geq p$, the identity $\|\widehat g_{i,t}\|=\min\{\|g_{i,t}\|,\lambda_t\}$ implies $\|\widehat g_{i,t}\|^r\leq\lambda_t^{r-p}\|g_{i,t}\|^p.$ Taking conditional expectations proves the higher-moment bound of $\widehat g_{i,t}$. Finally,
		\begin{align*}
			\|\widehat g_{i,t}-g_{i,t}\|
			&\leq\|g_{i,t}\|\mathbf1_{\{\|g_{i,t}\|>\lambda_t\}}\leq\lambda_t^{1-p}\|g_{i,t}\|^p.
		\end{align*}
		Conditional unbiasedness of $g_{i,t}$ and Jensen's inequality therefore yield $\bigl\|\E[\widehat g_{i,t}\mid\F_t]-h_{i,t}\bigr\|
		\leq\E[\|\widehat g_{i,t}-g_{i,t}\|\mid\F_t]\leq K_p\lambda_t^{1-p}.$
	\end{proof}
	
	\section{A martingale concentration inequality}
	\begin{lem}[Freedman's inequality~\cite{freedman1975tail}]\label{lem:freedman}
		Let $V_t$ be $\F_{t+1}$-measurable and satisfy $\E[V_t\mid\F_t]=0$ almost surely. Suppose that, almost surely, $|V_t|\leq A$ and $\sum_{t=1}^T\E[V_t^2\mid\F_t]\leq V$, where $A,V\geq0$ are deterministic. For every $\delta\in(0,1)$, with probability at least $1-\delta$,
		\begin{align}\label{freedman}
			\sum_{t=1}^T V_t \leq\sqrt{2V\ln(1/\delta)}+\frac{2A}{3}\ln(1/\delta).
		\end{align}
	\end{lem}
	
	\section{Cumulative estimation error}\label{proof:consensus-hp}
	\begin{lem}\label{lem:consensus-hp}
		Under Assumptions~\ref{ass:network}--\ref{ass:Fi}, 
		for any $\delta\in(0,1)$, with probability at least $1-\delta$, simultaneously for all $i\in[N]$,
		\begin{align}\label{lem-consensus-hp}
			&\sum_{t=1}^T\|\mathbf x_{-i,t}-x_{-i,t}\|\notag\\
			&\leq\frac{N(N-1)^{3/2}}{1-\beta}  \Bigg(c+K_p^{1/p}\sum_{t=1}^{T-1}\alpha_t\notag\\
			&\qquad+\sqrt{2K_p\ln\frac N\delta \sum_{t=1}^{T-1}\alpha_t^2\lambda_t^{2-p}}\notag\\
			&\qquad+\frac23\ln\frac N\delta \max_{t\in[T-1]}\{\alpha_t\lambda_t\}\Bigg).
		\end{align}
	\end{lem}
	
	\begin{proof}
		Let $\mathcal W_{-j}$ be the submatrix of $\mathcal W$ obtained by deleting its $j$th row and column. 
		Since $\mathcal W_{-j}$ is symmetric and nonnegative,
		the Perron--Frobenius and Rayleigh--Ritz theorems yield
		\(
		\|\mathcal W_{-j}\|_2
		=\max_{{ \|v\|=1\\v_j=0}}
		v^{\T}\mathcal Wv.
		\) 
		For any such $v$, write
		$v=a\mathbf1_N/\sqrt{N}+z$ with
		$z\perp\mathbf1_N$.
		Since $\|z\|^2=1-a^2$ and $a^2\le(N-1)/N$,
		\begin{align*}
			v^{\T}\mathcal Wv
			&=a^2+z^{\T}
			\left(\mathcal W-\frac{\mathbf1_N\mathbf1_N^{\T}}{N}\right)z\\
			&\le a^2+\beta\|z\|^2\le 1-\frac{1-\beta}{N}.
		\end{align*}
		Thus,
		\[
		\|\mathcal W_{-j}\|_2
		\le 1-\frac{1-\beta}{N}<1,
		\quad \forall j\in[N].
		\]
		
		Nonexpansiveness of projection gives
		\[
		\|x_{j,t+1}-x_{j,t}\|
		\le\alpha_t\|\widehat g_{j,t}\|.
		\]
		Let $\epsilon_{ij,t}:=x_{ij,t}-x_{j,t}$ and
		$\epsilon_{j,t}:=\col\{\epsilon_{ij,t}\}_{i\ne j}$.
		The consensus update gives
		\[
		\epsilon_{j,t+1}
		=(\mathcal W_{-j}\otimes I_d)\epsilon_{j,t}
		+\mathbf1_{N-1}\otimes(x_{j,t}-x_{j,t+1}).
		\]
		Consequently,
		\[
		\|\epsilon_{j,t+1}\|
		\le\left(1-\frac{1-\beta}{N}\right)
		\|\epsilon_{j,t}\|
		+\sqrt{N-1}\alpha_t\|\widehat g_{j,t}\|.
		\]
		Iterating this recursion and summing its  weights yield 
		\begin{align}\label{cons-hp-3}
			\sum_{t=1}^T\|\epsilon_{j,t}\|
			\le\frac{N}{1-\beta}\|\epsilon_{j,1}\|+\frac{N\sqrt{N-1}}{1-\beta}
			\sum_{t=1}^{T-1}\alpha_t\|\widehat g_{j,t}\|.
		\end{align}
		To bound the last sum, define
		\begin{align*}
			V_{j,t}:=\alpha_t\bigl(\|\widehat g_{j,t}\| -\E[\|\widehat g_{j,t}\|\mid\F_t]\bigr).
		\end{align*}
		Taking conditional expectation, $\E[V_{j,t}\mid\F_t]=0$ almost surely, so $\{V_{j,t}\}_{t\geq1}$ is a martingale difference. Moreover,  $0\leq\|\widehat g_{j,t}\|\leq\lambda_t$ yields $|V_{j,t}|\leq\alpha_t\lambda_t$. Lemma~\ref{lem:clip} also gives
		\begin{align*}
			\E[V_{j,t}^2\mid\F_t]
			&\leq\alpha_t^2\E[\|\widehat g_{j,t}\|^2\mid\F_t]
			\leq K_p\alpha_t^2\lambda_t^{2-p}.
		\end{align*}
		Applying Lemma~\ref{lem:freedman} with failure probability $\delta/N$ and using $\E[\|\widehat g_{j,t}\|\mid\F_t]\leq K_p^{1/p}$ gives
		\begin{align}\label{cons-hp-8}
			&\sum_{t=1}^{T-1}\alpha_t\|\widehat g_{j,t}\| \leq K_p^{1/p}\sum_{t=1}^{T-1}\alpha_t\\
			&\quad +\sqrt{2K_p\ln\frac N\delta
				\sum_{t=1}^{T-1}\alpha_t^2\lambda_t^{2-p}}+\frac23\ln\frac N\delta
			\max_{t\in[T-1]}\{\alpha_t\lambda_t\}.\notag
		\end{align}
		A union bound makes \eqref{cons-hp-8} valid for all $j$ on an event of probability at least $1-\delta$. On this event, use
		\begin{align*}
			\|\mathbf x_{-i,t}-x_{-i,t}\|
			&\leq\sum_{j\ne i}\|\epsilon_{j,t}\|,\qquad
			\|\epsilon_{j,1}\|\leq\sqrt{N-1}\,c
		\end{align*}
		in \eqref{cons-hp-3} to obtain \eqref{lem-consensus-hp}.
	\end{proof}

	\section{Projected update bound}\label{proof:projected-hp}
	\begin{lem}\label{lem:projected-hp}
		Under Assumptions~\ref{ass:network}--\ref{ass:Fi}, for any $i\in[N]$ and $\delta\in(0,1)$, with probability at least $1-\delta$, simultaneously for every $u_i\in X_i$,
		\begin{align}\label{lem-projected-hp}
			&\sum_{t=1}^T\langle\widehat g_{i,t},x_{i,t}-u_i\rangle\leq\frac{2B^2}{\alpha_T}
			+\frac{K_p}{2}\sum_{t=1}^T\alpha_t\lambda_t^{2-p}\notag\\
			&\quad+\frac12\sqrt{2K_p\ln\frac1\delta
				\sum_{t=1}^T\alpha_t^2\lambda_t^{4-p}}
			+\frac13\ln\frac1\delta
			\max_{t\in[T]}\{\alpha_t\lambda_t^2\}.
		\end{align}
	\end{lem}
	
	\begin{proof}
		For every $u_i\in X_i$, the projection inequality gives
		\begin{align*}
			\|x_{i,t+1}-u_i\|^2
			&\leq\|x_{i,t}-u_i\|^2+\alpha_t^2\|\widehat g_{i,t}\|^2\notag\\
			&\quad-2\alpha_t\langle\widehat g_{i,t},x_{i,t}-u_i\rangle.
		\end{align*}
		Summing from $t=1$ to $t=T$ and using $\|x_{i,t}-u_i\|\leq2B$ gives for every $u_i\in X_i$,
		\begin{align}\label{projected-hp-2}
			\sum_{t=1}^T \langle\widehat g_{i,t},x_{i,t}-u_i\rangle
			\leq \frac{2B^2}{\alpha_T}
			+\frac12\sum_{t=1}^T\alpha_t\|\widehat g_{i,t}\|^2,
		\end{align}
		where $\alpha_t$ is nonincreasing. Define the martingale differences
		\begin{align*}
			U_{i,t}:=\alpha_t\bigl(\|\widehat g_{i,t}\|^2
			-\E[\|\widehat g_{i,t}\|^2\mid\F_t]\bigr).
		\end{align*}
		They satisfy $|U_{i,t}|\leq\alpha_t\lambda_t^2$ and
		\begin{align*}
			\E[U_{i,t}^2\mid\F_t]
			&\leq\alpha_t^2\E[\|\widehat g_{i,t}\|^4\mid\F_t]
			\leq K_p\alpha_t^2\lambda_t^{4-p}.
		\end{align*}
		Thus Lemmas~\ref{lem:clip} and~\ref{lem:freedman} imply, with probability at least $1-\delta$,
		\begin{align}\label{projected-hp-3}
			&\sum_{t=1}^T\alpha_t\|\widehat g_{i,t}\|^2 \leq K_p\sum_{t=1}^T\alpha_t\lambda_t^{2-p} \notag\\
			&\quad +\sqrt{2K_p\ln\frac1\delta
				\sum_{t=1}^T\alpha_t^2\lambda_t^{4-p}}+\frac23\ln\frac1\delta
			\max_{t\in[T]}\{\alpha_t\lambda_t^2\}.
		\end{align}
		Substitution in \eqref{projected-hp-2} proves the claim. The event in~\eqref{projected-hp-3} does not depend on $u_i$, so the bound is uniform over all comparators.
	\end{proof}

	\section{Centered clipping fluctuations}\label{proof:centered-hp}
	\begin{lem}\label{lem:centered-hp}
		Under Assumptions~\ref{ass:network}--\ref{ass:Fi}, let $Z_{i,t}:=\widehat g_{i,t}-\E[\widehat g_{i,t}\mid\F_t]$. For any $i\in[N]$ and $\delta\in(0,1)$, each of the following inequalities holds with probability at least $1-\delta$:
		\begin{align}\label{centered-hp-2}
			&\left\|\sum_{t=1}^T Z_{i,t}\right\|\notag\\
			&\leq\sqrt d\left(\sqrt{2K_p\ln\frac{2d}\delta
				\sum_{t=1}^T\lambda_t^{2-p}}
			+\frac43\lambda_T\ln\frac{2d}\delta\right),\\
			&-\sum_{t=1}^T\langle Z_{i,t},x_{i,t}\rangle\notag\\
			&\leq B\sqrt{2K_p\ln\frac1\delta
				\sum_{t=1}^T\lambda_t^{2-p}}
			+\frac{4B}{3}\lambda_T\ln\frac1\delta.
			\label{centered-hp-1}
		\end{align}
	\end{lem}
	\begin{proof}
		Conditional expectation and Lemma~\ref{lem:clip} give $\E[Z_{i,t}\mid\F_t]=0$, $\|Z_{i,t}\|\leq2\lambda_t$, and
		\begin{align*}
			\E[\|Z_{i,t}\|^2\mid\F_t]
			&=\E[\|\widehat g_{i,t}\|^2\mid\F_t]
			-\|\E[\widehat g_{i,t}\mid\F_t]\|^2\\
			&\leq K_p\lambda_t^{2-p}.
		\end{align*}
		Apply Lemma~\ref{lem:freedman} to both signs of each coordinate of
		$Z_{i,t}$ with failure probability $\delta/(2d)$. A union bound over
		the $2d$ scalar events, together with
		$\|v\|\leq\sqrt d\max_{\ell\in[d]}|v_\ell|$, proves 
		\eqref{centered-hp-2}.
		
		Because $x_{i,t}$ is $\F_t$-measurable,
		$-\langle Z_{i,t},x_{i,t}\rangle$ is also a martingale difference. Its
		absolute value is at most $2B\lambda_t$, and its conditional second
		moment is at most $B^2K_p\lambda_t^{2-p}$. A further application of
		Lemma~\ref{lem:freedman}, using $\lambda_t\leq\lambda_T$, proves
		\eqref{centered-hp-1}.
	\end{proof}

	\section{Proof of Lemma \ref{lem:reg-hp}}\label{proof:reg-hp}
	\begin{proof}
		For every $u_i\in X_i$, decompose the linearized loss as
		\begin{align*}
			&\langle\nabla_i f_{i,t}(x_t),x_{i,t}-u_i\rangle\notag\\
			&=\langle\widehat g_{i,t},x_{i,t}-u_i\rangle
			+\langle\nabla_i f_{i,t}(x_t)-h_{i,t},x_{i,t}-u_i\rangle\notag\\
			&\quad+\langle h_{i,t}-\E[\widehat g_{i,t}\mid\F_t],x_{i,t}-u_i\rangle\notag\\
			&\quad-\langle Z_{i,t},x_{i,t}\rangle+\langle Z_{i,t},u_i\rangle.
		\end{align*}
		Since $\|x_{i,t}-u_i\|\leq2B$, the Lipschitz and clipping-bias bounds
		control the second and third terms. Sum over $t$ and then maximize over
		$u_i$ to obtain the pathwise inequality
		\begin{align}\label{reg-hp-1}
			\mathcal R_i(T)
			&\leq\max_{u_i\in X_i}\sum_{t=1}^T
			\langle\widehat g_{i,t},x_{i,t}-u_i\rangle\notag\\
			&\quad+2BL_i\sum_{t=1}^T\|\mathbf x_{-i,t}-x_{-i,t}\|
			+2BK_p\sum_{t=1}^T\lambda_t^{1-p}\notag\\
			&\quad-\sum_{t=1}^T\langle Z_{i,t},x_{i,t}\rangle
			+B\left\|\sum_{t=1}^T Z_{i,t}\right\|.
		\end{align}
		The last term bounds the comparator-dependent fluctuation uniformly,
		including when the maximizing comparator depends on the realized
		history. Thus no predictability assumption on that comparator is needed.
		Apply Lemmas~\ref{lem:consensus-hp} and~\ref{lem:projected-hp}, and each
		of the two inequalities in Lemma~\ref{lem:centered-hp}, with failure
		probability $\delta/4$. A union bound and substitution into
		\eqref{reg-hp-1} give \eqref{lem-reg-hp}.
	\end{proof}

	\section{Proof of Theorem~\ref{thm:reg-hp-general}}
	\label{proof:reg-hp-general}
	
	\begin{proof}
		Set $A:=1-a+b(2-p)$, $D:=1-b(p-1)$, and $H:=\max\{2b-a,0\}$. The parameter conditions imply $A,D\in(0,1)$ and $H<1$.
		Using
		\[
		\sum_{t=1}^T t^{-q}\leq\frac{T^{1-q}}{1-q},
		\qquad 0<q<1,
		\]
        we obtain
		\begin{align*}
			\sum_{t=1}^T\alpha_t\lambda_t^{2-p}
			\leq\frac{T^A}{A},\  
			\sum_{t=1}^T\lambda_t^{1-p}
			\leq\frac{T^D}{D},\ 
			\sum_{t=1}^{T-1}\alpha_t
			\leq\frac{T^{1-a}}{1-a}.
		\end{align*}
		Since $0<\alpha_t\leq1$, we also have
		\begin{align*}
			\sum_{t=1}^{T-1}\alpha_t^2\lambda_t^{2-p}
			&\leq\frac{T^A}{A},\\
			\sum_{t=1}^T\alpha_t^2\lambda_t^{4-p}
			&\leq
			\max_{t\in[T]}\{\alpha_t\lambda_t^2\}
			\sum_{t=1}^T\alpha_t\lambda_t^{2-p}\leq\frac{T^{A+H}}{A}.
		\end{align*}
		Moreover,
		\begin{align*}
			\sum_{t=1}^T\lambda_t^{2-p}
			&\leq T^{1+b(2-p)}=T^{D+b},\\
			\max_{t\in[T-1]}\{\alpha_t\lambda_t\}
			&\leq T^{\max\{b-a,0\}},\ 
			\max_{t\in[T]}\{\alpha_t\lambda_t^2\}
			=T^H.
		\end{align*}
		
		Let $L_\delta:=\ln(e/\delta)\geq1$.
		All logarithms in Lemma~\ref{lem:reg-hp} are bounded by
		constant multiples of $L_\delta$, with constants independent
		of $T$ and $\delta$.
		Recall that $\gamma=\max\{a,A,D\}$ and $\chi=\max\{b,2b-a\}$. Since $1-a\leq A\leq\gamma$ and $\max\{b-a,0\}\leq b\leq\chi$, substitution into Lemma~\ref{lem:reg-hp} gives, with probability
		at least $1-\delta$,
		\begin{align}\label{eq:rate-before-simplification}
			\mathcal R_i(T)
			&\leq C_i\Big[
			T^\gamma+T^\chi L_\delta\notag\\
			&\quad +\big(
			T^{A/2}+T^{(A+H)/2}+T^{(D+b)/2}
			\big)\sqrt{L_\delta}
			\Big].
		\end{align}
		Here and below, $C_i$ may be enlarged without introducing
		dependence on $T$ or $\delta$.
		
		Because $A\leq\gamma$, $A+H\leq\gamma+\chi$, and $D+b\leq\gamma+\chi$, each square-root term in~\eqref{eq:rate-before-simplification} is at most
		\[
		T^{(\gamma+\chi)/2}\sqrt{L_\delta} \leq\frac12T^\gamma+\frac12T^\chi L_\delta.
		\]
		Absorbing these terms into the constant proves~\eqref{def:reg-1}.
		
		Since $b=\frac{a+(2b-a)}2\leq\max\{a,2b-a\}$, we have $\max\{\gamma,\chi\}=\max\{a,A,D,2b-a\}=\eta<1$.
		The simplified bound follows from $L_\delta\geq1$.
	\end{proof}

	\section{Proof of Proposition~\ref{prop:network-cost}}
	\label{proof:network-cost}
	\begin{proof}
		For these schedules,
		\begin{align*}
			\sum_{t=1}^{T-1}\alpha_t
			&\leq\frac{p}{p-1}T^{1-1/p},\\
			\sum_{t=1}^{T-1}\alpha_t^2\lambda_t^{2-p}
			&=\sum_{t=1}^{T-1}\frac1t\leq1+\ln T,\\
			\max_{t\in[T-1]}\alpha_t\lambda_t&=1.
		\end{align*}
		Thus the consensus term in Lemma~\ref{lem:reg-hp} is at most the
		second term on the right-hand side of \eqref{eq:network-cost}.
		For the remaining terms, the same schedules give
		\begin{align*}
			\alpha_T^{-1}=\lambda_T
			&=\max_{t\in[T]}\alpha_t\lambda_t^2=T^{1/p},\\
			\sum_{t=1}^T\alpha_t\lambda_t^{2-p}
			=\sum_{t=1}^T\lambda_t^{1-p}
			&\leq pT^{1/p},\\
			\sum_{t=1}^T\alpha_t^2\lambda_t^{4-p}
			=\sum_{t=1}^T\lambda_t^{2-p}
			&\leq T^{2/p}.
		\end{align*}
		The last inequality follows from
		$\lambda_t^{2-p}=t^{2/p-1}$ and $2/p-1\geq0$.
		Set $L_\delta:=\ln(8d/\delta)>1$ and use
		$\ln(4/\delta)\leq L_\delta$ and
		$\sqrt{L_\delta}\leq L_\delta$ in the nonconsensus terms of
		Lemma~\ref{lem:reg-hp}. For example, it is sufficient to take
		\begin{align*}
			C_{\mathrm{loc}}
			:=&\,2B^2+\frac{pK_p}{2}+2pBK_p
			+\frac{\sqrt{2K_p}}2+\frac13\\
			&+B\sqrt{2K_p}(1+\sqrt d)
			+\frac{4B}{3}(1+\sqrt d).
		\end{align*}
		Substitution into the master bound proves the result.
	\end{proof}

\end{appendices}

\vspace{-0.7cm}
\footnotesize
\setlength{\bibsep}{0.3\baselineskip}
\bibliographystyle{elsarticle-num}
\bibliography{dos}

\end{document}